\documentclass{amsart}

\title[Integrable distribution not generated by a Hermann foliation]{An integrable distribution that is not generated by a Hermann foliation}
\author{}

\usepackage[T1]{fontenc}
\usepackage[utf8]{inputenc}
\usepackage{lmodern}

\usepackage{mathtools}

\usepackage{enumitem}

\usepackage[
  colorlinks=true,       
  linkcolor=blue,         
  citecolor=green,        
  filecolor=magenta,      
  urlcolor=cyan,          
  pdfborder={0 0 0},      
]{hyperref}

\theoremstyle{definition}

\newtheorem{theorem}{Theorem}[section]

\newtheorem{proposition}[theorem]{Proposition}

\newtheorem{theoremintro}{Theorem}

\newtheorem{definition}[theorem]{Definition}

\theoremstyle{remark}
\newtheorem{remark}[theorem]{Remark}

\numberwithin{equation}{section}

\newcommand{\R}{\mathbb{R}}
\newcommand{\Z}{\mathbb{Z}}
\newcommand{\N}{\mathbb{N}}

\author[M. Madera]{Matthieu Madera}
\author[R. Rubio]{Roberto Rubio}

\address{Universitat Aut\`onoma de Barcelona, 08193 Barcelona, Spain}
\email{matthieu.madera@uab.cat}
\email{roberto.rubio@uab.es}

\thanks{This project has been supported by MICIU/AEI/10.13039/501100011033 and the EU FEDER under the Ramón y Cajal fellowship RYC2020-030114-I and the grants CNS2024-154695 (DÉCOLLAGE) and PID2025-173178NB-I00 (GEN2GEN), and by AGAUR under the grant 2025 SGR 01322.
}

\begin{document}

\begin{abstract}
We provide the first example of an integrable distribution, giving rise to a singular foliation in the sense of a partition into leaves, that is not generated by a locally finitely generated and involutive module of compactly supported vector fields, which we call a Hermann foliation.

\end{abstract}

\maketitle

\vspace{-.5cm}

\section{Introduction}

A singular distribution, or simply a \textbf{distribution} $D$, on a smooth manifold $M$ is a choice of a linear subspace $D_x$ of the tangent space $T_xM$ for each $x$ in $M$. We say that $D$ is \textbf{smooth} when, for every $x$ in $M$ and every vector $v$ in $D_x$, there exists a vector field $X$ on $M$ taking values in $D$ such that $X(x)=v$. 

A partition of a manifold into connected injectively immersed submanifolds is called a singular foliation, or simply a \textbf{foliation}, when the associated tangent distribution is smooth. In this case, the submanifolds forming the partition are called \textbf{leaves}. Historically, a guiding question has been what the \textbf{integrability condition} for a smooth distribution to be tangent to a foliation is. 

For regular distributions, when the dimension of $D_x$ is constant and $D$ is then a subbundle, this question goes back to Pfaffian systems of partial differential equations, as studied by Frobenius in 1877. In modern language, Frobenius' theorem \cite{Fro1877} states that a subbundle of $TM$ is integrable if and only if it is \textbf{involutive}, that is, the space of sections of $D$ is closed under the Lie bracket. 

In general, when the dimension of $D_x$ may vary, the first sufficient condition for a smooth distribution to be tangent to a foliation was found in 1962 by Hermann  \cite{Her62}. He proved that if $F$ is a $\mathcal C^\infty(M)$-submodule of vector fields on $M$ that is locally finitely generated and involutive, then the distribution generated by this module is tangent to a foliation.  One can always assume these vector fields to have compact support and, in this case, we call such a module, as in \cite{ThesisLav2016}, a \textbf{Hermann foliation}.

Although Nagano proved in 1966 that, in the analytic context, the involutivity of a module of vector fields implies the integrability of the associated distribution \cite{Nag66}, it is worth noticing that, in the smooth setting, this is no longer true. Indeed, one can find examples of involutive smooth distributions that are not tangent to a foliation \cite{Sus73}. Therefore, Hermann's additional condition of locally finite generation cannot be omitted. 

It was finally in 1973 that, independently, Stefan and Sussmann  fully characterized the integrability of a smooth distribution. Their result states that a distribution is integrable if and only if it is generated by some module of vector fields whose local flows preserve the distribution \cite{Sus73, Ste74}. A historical review of these results can be found in \cite{Lav2018}; see also \cite{LGLR2025} for further background.

Although the Stefan--Sussmann theorem implies Hermann's result, most of the recent research on singular foliations (see, for instance, \cite{AS2009, AZ2014, BBLM:20, LGLS2020, LGR2021}) has used as a definition what we call here a Hermann foliation, which is an \textit{a priori} more restrictive notion.  

Hence, whether every integrable distribution can be generated by a Hermann foliation remains an elusive and important question (for a recent reference, see \cite{Miy2024}). As a matter of fact, if a distribution is integrable, then the module of all vector fields tangent to this distribution is involutive, but in general not locally finitely generated. On the other hand, every smooth distribution (integrable or not) is generated by some globally finitely generated module of vector fields \cite{DLPR2012}, but such a module is in general not involutive. The question is whether we can always find a module satisfying \emph{both} conditions.

The goal of this paper is to answer this question in the negative.

\begin{theoremintro}\label{Main theorem}
    There exist a manifold $M$ and an integrable distribution $D$ on $M$ that is not generated by any Hermann foliation.
\end{theoremintro}

The interest in this type of question is also shown by the recent result \cite[Thm. 6.2]{MRS2026}, providing a sufficient condition (being infinitesimally closed) for the module of all vector fields tangent to a singular Riemannian foliation to be locally finitely generated.

Theorem \ref{Main theorem} shows that using the term `singular foliation' for a Hermann foliation can be misleading, so we propose using the term singular foliation for the partition into leaves and the term Hermann foliation when working with submodules. 

\bigskip

\textbf{Acknowledgements: } We thank Marius Crainic, Camille Laurent-Gengoux,  Ruben Louis, Ken Richardson and Leonid Ryvkin for helpful discussions and for confirming that the question we address in this paper was still open.

\bigskip

\textbf{AI disclosure: } Interaction with Claude Fable 5.2 suggested the counterexample described in Section \ref{Section The counterexample} together with a proof. However, this article has been fully written, with no AI assistance other than proofreading the final version, by the authors, who take full responsibility for its content. The proof here represents their own personal understanding. 

\section{Integrable distributions and Hermann foliations}\label{Section Integrable distributions and the Stefan-Sussmann theorem}

Let $M$ be a smooth manifold and let $D\subseteq TM$ be a smooth distribution, as defined in the introduction. We denote by $\Gamma(D)$ the $\mathcal C^\infty(M)$-module of global vector fields tangent to $D$.

An immersed submanifold $i:S\to M$ is said to be an \textbf{integral submanifold} of $D$ if for every point $s$ in $S$, the equality $\mathrm{d}_si(T_sS)=D_{i(s)}$ holds. The distribution $D$ is said to be \textbf{integrable} if through each point $x$ passes an integral submanifold of~$D$. The next result justifies the fact that integrable distributions provide foliations.

\begin{proposition}
    (\cite[Thm. 4.2]{Sus73}) Suppose that $D$ is integrable, then through each point passes a unique maximal connected integral submanifold of $D$. The maximal connected integral submanifolds form a foliation of $M$.
\end{proposition}

If the distribution $D$ is integrable, then it has to be \textbf{involutive}, that is, $\Gamma(D)$ is stable under the Lie bracket. Frobenius' theorem states that for a regular distribution, or equivalently a subbundle of $TM$, this condition is also sufficient. In general, involutivity is not enough. The following result, proved independently by Stefan and Sussmann, gives a characterization of integrability.

\begin{theorem}\label{Theorem Stefan-Sussmann}
    (\cite[Thm. 4.2]{Sus73}, \cite[Cor. of Thm. 5]{Ste74}) The distribution $D$ is integrable if and only if for every vector field $X$ in $\Gamma(D)$, its local flow preserves $D$, that is, for every $x$ in $M$ and every time $t$ in $\R$ for which the flow $\varphi^X_t$ at time $t$ of $X$ is defined at $x$, the equality $\mathrm{d}_x\varphi^X_t(D_x)=D_{\varphi^X_t(x)}$ holds.
\end{theorem}

\begin{remark}
    Both Stefan and Sussmann proved that if $F$ is a module of vector fields generating a distribution $D$, the latter is integrable if and only if the local flow of every vector field in $F$ preserves $D$. The two formulations are equivalent.
\end{remark}

However, the first sufficient condition for a family of vector fields to generate an integrable distribution (apart from the regular case) was actually provided by Hermann via the following result.

\begin{theorem}\label{Hermann}
    (\cite[Thm. 2.2]{Her62}) Let $F$ be a $\mathcal C^\infty(M)$-module of vector fields on $M$ that is involutive and locally finitely generated. Then the distribution generated by $F$ is integrable.
\end{theorem}

Here, the module $F$ is said to be involutive if it is a Lie subalgebra of the Lie algebra of vector fields, and it is said to be locally finitely generated if every point $x$ in $M$ has an open neighbourhood $U$ and a finite family of vector fields $\{X_1,\dots,X_r\}\subset F$ such that for every  $X\in F$, there exists a family of functions $\{\lambda_j\}\subset \mathcal C^\infty(U)$ such that, on $U$, we have 
$$
X=\sum_{j=1}^r\lambda_jX_j.
$$

Following Theorem \ref{Hermann}, and for practical reasons, most of the recent developments in foliation theory have been made starting from the following definition, which is often referred to as a `singular foliation'.

\begin{definition}\label{Definition Singular foliation}
    A \textbf{Hermann foliation} on $M$ is a $\mathcal C^\infty(M)$-module of compactly supported vector fields on $M$ that is involutive and locally finitely generated.
\end{definition}

\begin{remark}
    For more details on the reason why it is equivalent, and more convenient, to use modules of \emph{compactly supported} vector fields, we refer to the discussions in \cite[Lem. C.18]{CFM2021} and \cite[Sec. 2.1.2]{LGLR2025}.  
\end{remark}

According to Theorem \ref{Hermann}, a Hermann foliation generates an integrable distribution, and therefore a foliation of $M$. The converse is not true, as we prove next.

\section{Proof of Theorem \ref{Main theorem}: the counterexample}\label{Section The counterexample}

Let $M=\left(\R/\Z \right)\times \R$ with coordinates $(\theta,w)$. Let $V$ be the vector field given by 
$$
V\coloneqq\partial_\theta-\ln(2)w\partial_w.
$$
Let $\gamma_0$ and $\gamma_1$ be, respectively, the orbits of the points $(0,0)$ and  $(0,1)$ for the flow of $V$. From these data, consider the distribution $D$ given at every point $x$ of $M$ by 
$$
D_x\coloneqq
\begin{cases}
    T_xM & \textnormal{ if } x\in M\setminus\left(\gamma_0\cup\gamma_1\right),\\
    \R V(x) & \textnormal{ if } x\in \gamma_0\cup\gamma_1.
\end{cases}
$$
The distribution $D$ is smooth and integrable, as it is tangent to the foliation given by $\gamma_0$, $\gamma_1$ and the two open subsets given by the connected components of $M\setminus\left(\gamma_0\cup\gamma_1\right)$.

Let $W$ be any open neighbourhood of $\gamma_0$. We will prove that
there is no Hermann foliation on $W$ that generates the distribution $D$.
For contradiction, we assume that there exists a locally finitely generated and involutive module $F$ of compactly supported vector fields on $W$ that generates the distribution $D$. 
    
Since $\gamma_0=\left(\R/\Z\right)\times \{0\}$ is compact, we can cover it by a finite number of open subsets $U_\alpha$ of $W$ such that $F$ is finitely generated on each $U_\alpha$. Let $X_1,\dots,X_r\in F$ be some generators of $F$ on these open subsets and let $N_0$ be the open subset of $W$ given by $\bigcup_\alpha U_\alpha$. Choosing a partition of unity subordinate to $\{U_\alpha\}$, we have that, for every $X\in F$, there exist $\{\lambda_j\}\subset\mathcal C^\infty(N_0)$ such that, on $N_0$, we have 
$$
X=\sum_{j=1}^r\lambda_jX_j.
$$

{\bfseries We now prove that there exists a vector field $Z$ in $F$ that satisfies $\mathrm{d}\theta(Z)=1$ in a neighbourhood of $\gamma_0$.}
Let $a_j\coloneqq\mathrm{d}\theta(X_j)$,  $a\coloneqq\sum_ja_j^2$ and  $Z_0\coloneqq\sum_ja_jX_j$. The vector field $Z_0$ is in $F$, since $F$ is a module. At a point $x$ in $\gamma_0\cup\gamma_1$, we have that $X_j=a_jV$, as $X_j$ and $V$ are parallel and $\mathrm d\theta(V)=1$. Therefore, we have $Z_0=aV$ on $\gamma_0\cup\gamma_1$. As $a$ is positive on the compact curve $\gamma_0$, we can choose a smooth function $\chi$ with compact support in $\{a>0\}\cap N_0$ such that $\chi=1$ on a neighbourhood $N$ of $\gamma_0$. With that choice, $Z\coloneqq\left(\chi/a \right)Z_0$ is a vector field in $F$ with $\mathrm{d}\theta(Z)=1$ on $N$.

The vector fields $Z$ and all the $X_j$ are parallel on $\gamma_0\cup\gamma_1$.  {\bfseries We next study a map describing how far $Z$ is from being parallel to all the $X_j$ outside of $\gamma_0\cup\gamma_1$.}
Let $\omega\coloneqq\mathrm d\theta\wedge\mathrm{ d}w$ be the usual volume form on $M$, and $u_j$ be the smooth function on $M$ given by 
$$
u_j\coloneqq\omega(Z,X_j).
$$
From these data, $u\coloneqq(u_1,\dots,u_r)$ is a smooth map from $M$ to $\R^r$.

For $x$ in $N$, we have that $u(x)=0$ if and only if $x$ is in $(\gamma_0\cup\gamma_1)\cap N$. Indeed, on $\gamma_0\cup\gamma_1$, the vector fields $X_j$, $V$ and $Z$ are parallel for every $j$. On the other hand, outside of $\gamma_0\cup\gamma_1$, the family of vector fields $\{X_j\}$ generates the whole tangent bundle $TN$ and $Z$ does not vanish, so at least one $u_j$ does not vanish at a given point $x$.

The following holds for every $j\in\{1,\dots,r\}$:
\begin{align*}
    \mathcal L_Zu_j & = \mathcal L_Z(\omega(Z,X_j)) 
    = (\mathcal L_Z\omega)(Z,X_j)+\omega(Z,[Z,X_j]).
\end{align*}
As $F$ is involutive, for every $j$, the bracket $[Z,X_j]$ lies in $F$, so there exists a family of functions $\{\mu_{j,k}\}\subset \mathcal C^\infty(N)$ such that, on $N$, we have the equality
$$
[Z,X_j]=\sum_{k=1}^r\mu_{j,k}X_k.
$$
Therefore, on $N$, we get that
\begin{align*}
    \mathcal L_Zu_j & = \mathrm{div}_\omega(Z)\omega(Z,X_j)+\omega\left(Z,\sum_{k=1}^r\mu_{j,k}X_k\right) \\
    &= \mathrm{div}_\omega(Z)u_j+\sum_{k=1}^r\mu_{j,k}u_k.
\end{align*}

Hence, there exists a smooth map $\Lambda:N\to \mathcal M_r(\R)$ such that 
\begin{equation}\label{Equation Z u}
    \mathcal L_Zu=\Lambda u.
\end{equation}
Up to shrinking the open subset $N$ of $W$, we can assume that the function $N\to \R$ given by $x\mapsto \|\Lambda(x)\|$ is bounded by a constant $b\in \R_{>0}$, where $\|\cdot\|$ is the operator norm associated with the Euclidean norm on $\R^r$. 

{\bfseries Equation \eqref{Equation Z u} can be used to obtain estimates on the norm of $u$ on integral curves of $Z$.}
If $c:[0,1]\to N$ is an integral curve of $Z$, we have 
\begin{align*}
                \frac{\mathrm{d}}{\mathrm d t}\left(\|u(c(t))\|^2\right) & = \mathrm d_t \left(\|\cdot\|^2\circ u \circ c\right)(1) 
            = \left(\mathrm{d}_{u(c(t))}\|.\|^2\right)\circ \left(\mathrm d_{c(t)}u\right)\left(\frac{\mathrm d}{\mathrm dt}(c(t))\right) \\
            &= 2\langle u(c(t)),\mathrm d_{c(t)}u(Z(c(t))) \rangle 
            = 2\langle u(c(t)),\mathcal L_Zu(c(t)) \rangle \\
            &= 2\langle u(c(t)),\Lambda(c(t))u(c(t)) \rangle 
            \geq -2\|u(c(t))\|\|\Lambda(c(t))u(c(t))\|\\
            &\geq -2b\|u(c(t))\|^2.        
\end{align*}
Therefore, by Grönwall's inequality, we have
\begin{equation}\label{Equation Gronwall}
    \|u(c(1))\|^2\geq e^{-2b}\|u(c(0))\|^2.
\end{equation}

{\bfseries On the other hand, we study the first return map of the vector field $Z$ around the closed orbit $\gamma_0$.}
Let $\zeta_t$ be the flow of $Z$ at time $t$. Since $\mathrm d\theta (Z)=1$ on $N$, there exists $\varepsilon>0$ such that, for each $w\in(-\varepsilon,\varepsilon)$, we have
$$
\zeta_1(0,w)=(0,P(w))
$$
for a smooth function $P:(-\varepsilon,\varepsilon)\to \R$. The function $P$ is the first return map associated to the compact curve $\gamma_0$, the vector field $Z$ and the transverse submanifold $\{\theta=0\}$.

Since on $\gamma_1\cap N$ we have $Z=V$, we obtain that, for any sufficiently large integer $n$, the map $P$ satisfies 
$$
P\left(\frac{1}{2^n}\right)={\frac{1}{2^{n+1}}}.
$$
We infer that $P(0)=0$ and $P'(0)=\frac{1}{2}$. Hence, up to changing $\varepsilon$, we have that for every $w$ in $(-\varepsilon,\varepsilon)$, 
$$
\vert P(w)\vert\leq \frac{3}{4}\vert w\vert.
$$
Take $w_0  \in (0,\varepsilon)\setminus \{\frac{1}{2^n},~n\in \Z\}$ and let $(w_n)$ be defined recursively by $w_{n+1}=P(w_n)$. It follows immediately that, for every $n$, we have
$$
\vert w_n\vert\leq  \left(\frac{3}{4}\right)^n\vert w_0\vert.
$$

\textbf{Finally, we use this and the estimates on $u$ to reach a contradiction.} The map $f:\R\to \R^r$ given by $f(w)\coloneqq u(0,w)$ measures how far the vector field $Z$ is from being parallel to every $X_j$ on the transverse submanifold $\{\theta=0\}$. Let $w$ be in $(0,\varepsilon)$. Applying \eqref{Equation Gronwall} to the curve $t\in[0,1]\mapsto \zeta_t(0,w)$, we get that 
$$
\|f(P(w))\|\geq e^{-b}\|f(w)\|.
$$
Hence, for any $s>0$, we have that 
$$
\frac{\|f(w_n)\|}{\vert w_n\vert^s}\geq \left(e^{-b}\cdot\left(\frac{4}{3}\right)^s\right)^n\frac{\|f(w_0)\|}{\vert w_0\vert^s}.
$$
As $f(w_0)\neq 0$, since $(0,w_0)$ is not in $\gamma_0\cup\gamma_1$, for a fixed  large enough $s$ we have that 
$$
\frac{\|f(w_n)\|}{\vert w_n\vert^s}\geq K
$$
for some positive constant $K$, so $f$ is not flat at $0$. This implies that there exist $p\in \N_{\geq 1}$ and a neighbourhood $U$ of $0$ where $f=w^pg$ for some $g:U\to \R^r$ nowhere vanishing. But this contradicts the fact that $f(\frac{1}{2^n})=0$ for every $n\in \N$. 

This finishes the proof of Theorem \ref{Main theorem}. \hfill $\qed$

\footnotesize{\bibliographystyle{alpha}\bibliography{main}}

@article {Fro1877,
    AUTHOR = {Frobenius, Georg},
     TITLE = {Ueber das {P}faffsche {P}roblem},
   JOURNAL = {J. Reine Angew. Math.},
  FJOURNAL = {Journal f\"ur die Reine und Angewandte Mathematik. [Crelle's
              Journal]},
    VOLUME = {82},
      YEAR = {1877},
     PAGES = {230--315},
      ISSN = {0075-4102,1435-5345},
   MRCLASS = {99-04},
  MRNUMBER = {1579710},
       DOI = {10.1515/crll.1877.82.230},
       URL = {https://doi.org/10.1515/crll.1877.82.230},
}

@article {Her62,
    AUTHOR = {Hermann, Robert},
     TITLE = {The differential geometry of foliations. {II}},
   JOURNAL = {J. Math. Mech.},
  FJOURNAL = {J. Math. Mech.},
    VOLUME = {11},
      YEAR = {1962},
     PAGES = {303--315},
   MRCLASS = {53.50 (57.00)},
  MRNUMBER = {142131},
MRREVIEWER = {Shlomo\ Sternberg},
}

@article {Nag66,
    AUTHOR = {Nagano, Tadashi},
     TITLE = {Linear differential systems with singularities and an
              application to transitive {L}ie algebras},
   JOURNAL = {J. Math. Soc. Japan},
  FJOURNAL = {Journal of the Mathematical Society of Japan},
    VOLUME = {18},
      YEAR = {1966},
     PAGES = {398--404},
      ISSN = {0025-5645,1881-1167},
   MRCLASS = {57.70 (17.30)},
  MRNUMBER = {199865},
MRREVIEWER = {H.\ A.\ Eliopoulos},
       DOI = {10.2969/jmsj/01840398},
       URL = {https://doi.org/10.2969/jmsj/01840398},
}

@article {Sus73,
    AUTHOR = {Sussmann, H\'ector J.},
     TITLE = {Orbits of families of vector fields and integrability of
              distributions},
   JOURNAL = {Trans. Amer. Math. Soc.},
  FJOURNAL = {Transactions of the American Mathematical Society},
    VOLUME = {180},
      YEAR = {1973},
     PAGES = {171--188},
      ISSN = {0002-9947,1088-6850},
   MRCLASS = {58A30 (53C10)},
  MRNUMBER = {321133},
MRREVIEWER = {A.\ Morimoto},
       DOI = {10.2307/1996660},
       URL = {https://doi.org/10.2307/1996660},
}

@article {Ste74,
    AUTHOR = {Stefan, Peter},
     TITLE = {Accessible sets, orbits, and foliations with singularities},
   JOURNAL = {Proc. London Math. Soc. (3)},
  FJOURNAL = {Proceedings of the London Mathematical Society. Third Series},
    VOLUME = {29},
      YEAR = {1974},
     PAGES = {699--713},
      ISSN = {0024-6115,1460-244X},
   MRCLASS = {58D05 (49E15 57D40)},
  MRNUMBER = {362395},
MRREVIEWER = {M.\ L.\ Gromov},
       DOI = {10.1112/plms/s3-29.4.699},
       URL = {https://doi.org/10.1112/plms/s3-29.4.699},
}

@article {AS2009,
    AUTHOR = {Androulidakis, Iakovos and Skandalis, Georges},
     TITLE = {The holonomy groupoid of a singular foliation},
   JOURNAL = {J. Reine Angew. Math.},
  FJOURNAL = {Journal f\"ur die Reine und Angewandte Mathematik. [Crelle's
              Journal]},
    VOLUME = {626},
      YEAR = {2009},
     PAGES = {1--37},
      ISSN = {0075-4102,1435-5345},
   MRCLASS = {58H05 (46L80 57R30 58J42)},
  MRNUMBER = {2492988},
MRREVIEWER = {Yuri\ A.\ Kordyukov},
       DOI = {10.1515/CRELLE.2009.001},
       URL = {https://doi.org/10.1515/CRELLE.2009.001},
}

@article {LGLS2020,
    AUTHOR = {Laurent-Gengoux, Camille and Lavau, Sylvain and Strobl,
              Thomas},
     TITLE = {The universal {L}ie {$\infty$}-algebroid of a singular
              foliation},
   JOURNAL = {Doc. Math.},
  FJOURNAL = {Documenta Mathematica},
    VOLUME = {25},
      YEAR = {2020},
     PAGES = {1571--1652},
      ISSN = {1431-0635,1431-0643},
   MRCLASS = {57R30 (32S65 58H05)},
  MRNUMBER = {4164730},
MRREVIEWER = {Hiraku\ Nozawa},
}

@incollection {Miy2024,
    AUTHOR = {Miyamoto, David},
     TITLE = {Singular foliations through diffeology},
 BOOKTITLE = {Recent advances in diffeologies and their applications},
    SERIES = {Contemp. Math.},
    VOLUME = {794},
     PAGES = {139--160},
 PUBLISHER = {Amer. Math. Soc., [Providence], RI},
      YEAR = {2024},
      ISBN = {978-1-4704-7254-2; [978147047607]},
   MRCLASS = {53C12 (37C86 58A40)},
  MRNUMBER = {4712602},
       DOI = {10.1090/conm/794/15940},
       URL = {https://doi.org/10.1090/conm/794/15940},
}

@incollection {LGLR2025,
    AUTHOR = {Laurent-Gengoux, Camille and Louis, Ruben and Ryvkin, Leonid},
     TITLE = {What is a singular foliation?},
 BOOKTITLE = {Advances in {P}oisson geometry},
    SERIES = {Adv. Courses Math. CRM Barcelona},
     PAGES = {123--261},
 PUBLISHER = {Birkh\"auser/Springer, Cham},
      YEAR = {2025},
      ISBN = {978-3-031-86388-2; 978-3-031-86657-9},
   MRCLASS = {53C12},
  MRNUMBER = {4952772},
       DOI = {10.1007/978-3-031-86657-9\_3},
       URL = {https://doi.org/10.1007/978-3-031-86657-9_3},
}

@book {CFM2021,
    AUTHOR = {Crainic, Marius and Fernandes, Rui Loja and M{\u a}rcu{\c t},
              Ioan},
     TITLE = {Lectures on {P}oisson geometry},
    SERIES = {Graduate Studies in Mathematics},
    VOLUME = {217},
 PUBLISHER = {American Mathematical Society, Providence, RI},
      YEAR = {2021},
     PAGES = {xix+479},
      ISBN = {978-1-4704-6430-1},
   MRCLASS = {53D17 (22Exx 53Dxx 58Hxx)},
  MRNUMBER = {4328925},
MRREVIEWER = {Jochen\ Merker},
       DOI = {10.1090/gsm/217},
       URL = {https://doi.org/10.1090/gsm/217},
}

@article {Lav2018,
    AUTHOR = {Lavau, Sylvain},
     TITLE = {A short guide through integration theorems of generalized
              distributions},
   JOURNAL = {Differential Geom. Appl.},
  FJOURNAL = {Differential Geometry and its Applications},
    VOLUME = {61},
      YEAR = {2018},
     PAGES = {42--58},
      ISSN = {0926-2245,1872-6984},
   MRCLASS = {53C12 (37C85 57R27 58A30)},
  MRNUMBER = {3856749},
MRREVIEWER = {Jes\'us\ Muci\~no-Raymundo},
       DOI = {10.1016/j.difgeo.2018.07.005},
       URL = {https://doi.org/10.1016/j.difgeo.2018.07.005},
}

@article {DLPR2012,
    AUTHOR = {Drager, Lance D. and Lee, Jeffrey M. and Park, Efton and
              Richardson, Ken},
     TITLE = {Smooth distributions are finitely generated},
   JOURNAL = {Ann. Global Anal. Geom.},
  FJOURNAL = {Annals of Global Analysis and Geometry},
    VOLUME = {41},
      YEAR = {2012},
    NUMBER = {3},
     PAGES = {357--369},
      ISSN = {0232-704X,1572-9060},
   MRCLASS = {57R22 (57R25 58A30)},
  MRNUMBER = {2886203},
MRREVIEWER = {Daniel\ Belti\c t\u a},
       DOI = {10.1007/s10455-011-9287-8},
       URL = {https://doi.org/10.1007/s10455-011-9287-8},
}

@article{MRS2026,
      title={Reeb stability for singular {R}iemannian foliations}, 
      author={Mateus de Melo and Laura Ribeiro dos Santos and Ivan Struchiner},
      year={2026},
      journal={arXiv:2611.33609},
      archivePrefix={arXiv},
      primaryClass={math.DG},
     url={https://arxiv.org/abs/2611.33609}, 
}

@phdthesis{ThesisLav2016,
  TITLE = {{Lie infinity-algebroids and singular foliations}},
  AUTHOR = {Lavau, Sylvain},
  URL = {https://theses.hal.science/tel-01447963},
  NUMBER = {2016LYSE1215},
  SCHOOL = {{Universit{\'e} de Lyon}},
  YEAR = {2016},
  MONTH = Nov,
  DOI = {10.70675/6ffda87dzd8e0z44fezb674z76132884b669},
  TYPE = {PhD thesis},
  HAL_ID = {tel-01447963},
  HAL_VERSION = {v1},
}

@article {BBLM:20,
    AUTHOR = {Bischoff, Francis and Bursztyn, Henrique and Lima, Hudson and
              Meinrenken, Eckhard},
     TITLE = {Deformation spaces and normal forms around transversals},
   JOURNAL = {Compos. Math.},
  FJOURNAL = {Compositio Mathematica},
    VOLUME = {156},
      YEAR = {2020},
    NUMBER = {4},
     PAGES = {697--732},
      ISSN = {0010-437X,1570-5846},
   MRCLASS = {58H15 (53D17 53D18)},
  MRNUMBER = {4065067},
MRREVIEWER = {Paulo\ Carrillo Rouse},
       DOI = {10.1112/s0010437x1900784x},
       URL = {https://doi.org/10.1112/s0010437x1900784x},
}

@article {LGR2021,
    AUTHOR = {Laurent-Gengoux, Camille and Ryvkin, Leonid},
     TITLE = {The neighborhood of a singular leaf},
   JOURNAL = {J. \'Ec. polytech. Math.},
  FJOURNAL = {Journal de l'\'Ecole polytechnique. Math\'ematiques},
    VOLUME = {8},
      YEAR = {2021},
     PAGES = {1037--1064},
      ISSN = {2429-7100,2270-518X},
   MRCLASS = {53C12 (57R30 93B18)},
  MRNUMBER = {4263793},
MRREVIEWER = {Sylvain\ Lavau},
       DOI = {10.5802/jep.165},
       URL = {https://doi.org/10.5802/jep.165},
}

@article {AZ2014,
    AUTHOR = {Androulidakis, Iakovos and Zambon, Marco},
     TITLE = {Holonomy transformations for singular foliations},
   JOURNAL = {Adv. Math.},
  FJOURNAL = {Advances in Mathematics},
    VOLUME = {256},
      YEAR = {2014},
     PAGES = {348--397},
      ISSN = {0001-8708,1090-2082},
   MRCLASS = {53C12 (22A25 53C29 58H05)},
  MRNUMBER = {3177296},
MRREVIEWER = {Liviu\ Octavian\ Popescu},
       DOI = {10.1016/j.aim.2014.02.003},
       URL = {https://doi.org/10.1016/j.aim.2014.02.003},
}

\end{document}